\documentclass[11pt,reqno]{amsart}
\usepackage[T1]{fontenc}
\usepackage{lmodern,amssymb,mathtools}
\usepackage[a4paper,hmargin=29mm,top=27mm,bottom=25mm]{geometry}
\usepackage[hidelinks]{hyperref}
\usepackage{cite}
\allowdisplaybreaks[1]
\newtheorem{main}{Theorem}

\newtheorem{theorem}{Theorem}[section]
\newtheorem{lemma}[theorem]{Lemma}
\newtheorem{proposition}[theorem]{Proposition}
\newtheorem{corollary}[theorem]{Corollary}
\theoremstyle{remark}

\numberwithin{equation}{section}

\newcommand{\R}{\mathbb R}
\newcommand{\Sn}{S^{n-1}}
\newcommand{\HH}{\mathcal H}
\newcommand{\E}{\mathcal E}
\newcommand{\F}{F^{(a)}_q}
\newcommand{\G}{F^{(a)}_{0,q}}

\newcommand{\intr}{\operatorname{int}}

\newcommand{\supp}{\operatorname{supp}}
\newcommand{\diam}{\operatorname{diam}}

\title[The discrete logarithmic Minkowski problem]{The discrete logarithmic Minkowski problem for fractional affine area measures}
\author[A.-J. Li]{Ai-Jun Li}
\address[A.-J. Li]{School of Science, Zhejiang University of Science and Technology, Hangzhou 310023, China}
\email{liaijun72@163.com}
\author[Q. Huang]{Qingzhong Huang}
\address[Q. Huang]{College of Data Science, Jiaxing University, Jiaxing 314001, China}
\email{hqz376560571@163.com}
\date{}

\begin{document}

\begin{abstract}
Let $q>-1$ with $q\neq 0$. We prove that every positive discrete measure on the unit sphere $\Sn$ whose support positively spans $\R^n$ and satisfies the essential subspace concentration condition is the logarithmic fractional affine area measure $\G(P,\cdot)$ of a convex polytope $P$ containing the origin in its interior, without requiring evenness of the data. When the prescribed normals partition into complementary linear subspaces, any solution must assign to each subspace a proportion of the total mass equal to its relative dimension. Moreover, this balance condition is sufficient whenever the conditional data obey strict subspace concentration inequalities within each factor. For products of simplices, we obtain a complete classification of solutions: any two differ by independent factor dilations preserving total volume. Conversely, by truncating a single vertex of a regular simplex and shifting the origin, we show that an essential line can carry any prescribed mass fraction in $(0,1)$, demonstrating that subspace concentration is not necessary in the non-symmetric setting. Finally, for $-1<q<0$, we determine the exact leading asymptotic coefficient of the mass concentrated on a newly truncated facet of depth $\delta$, showing it scales as $\delta^{n-1+q}$, and in the plane we compute both iterated limits as $\delta\downarrow 0$ and $q\downarrow -1$ explicitly.
\end{abstract}

\thanks{The first author was supported by NSFC (Grant No.~12571146 and 12231006). The second author was supported by NSFC (Grant No.~11701219) and the Qin Shen Scholar Program of Jiaxing University.}

\maketitle

\section{Introduction}

The classical Minkowski problem asks for necessary and sufficient conditions under which a finite Borel measure $\mu$ on the unit sphere $\Sn$ arises as the surface area measure $S_K$ of a convex body $K$ in $n$-dimensional Euclidean space $\R^n$. In the discrete setting, where $\mu=\sum_{i=1}^N s_i\delta_{u_i}$ is supported on distinct unit vectors $u_1,\ldots,u_N$ with $s_i>0$, Minkowski's theorem \cite{xz56,xz01,xz63} asserts that a polytope with outer facet normals $u_i$ and facet areas $s_i$ exists if and only if the $u_i$ span $\R^n$ and satisfy $\sum_{i=1}^N s_i u_i=0$. Furthermore, such a polytope is unique up to translation. For general measures,  Aleksandrov's
extension of Minkowski's existence theorem shows that there exists a
convex body $K$ with $S_K=\mu$ if and only if
\[
\int_{\Sn} u\,d\mu(u)=0
\]
and $\mu$ is not concentrated on any great subsphere. Moreover, the
solution is unique up to translation; see \cite{xz56,xz01,xz63}.

Let $\mathcal{K}_o^n$ denote the class of all convex bodies in $\mathbb{R}^n$ that contain the origin in their interiors.   Within Lutwak's $L_p$ Brunn--Minkowski theory \cite{xz49}, built upon Firey's $L_p$ addition \cite{Firey}, the classical surface area measure is replaced by the $L_p$ surface area measure $dS_p(K,\cdot)=h_K^{1-p}\,dS_K$ of $K\in\mathcal{K}_o^n$, where $h_K(u)$ is the support function  $K$.  The associated $L_p$ Minkowski problem prescribes this measure,
\begin{equation}\label{e1}
	S_p(K,\cdot)=\mu.
\end{equation}
Suppose $K$ has $C^2$ boundary and everywhere positive Gauss curvature, and the prescribed measure has density $f$ with respect to $du$.  Write $h=h_K$. Then \eqref{e1} becomes the Monge--Amp\`ere equation (see, e.g.\cite{xz63,xz19})
\[
h^{1-p}\det\!\big(\nabla_S^2h+hI\big)=f,
\]
where $\nabla_S^2$ is the covariant Hessian on $\Sn$ and $I$ is the identity map.
 For a polytope $P\in\mathcal{K}_o^n$ with facet normals $u_i$ and areas $s_i$, the discrete equation $S_p(P,\cdot)=\mu$ prescribes the weighted masses $h_P(u_i)^{1-p}s_i$. When $p=0$, this becomes the logarithmic Minkowski problem, which prescribes the cone-volume measure $V_P=\frac{1}{n}S_0(P,\cdot)$. Unlike the classical case $p=1$, the support heights depend on the location of the origin. Consequently, translation invariance fails, and existence is tied to the geometric distribution of the support. For further development of the $L_p$ Minkowski problem, see \cite{xz53,xz19,xz03,xz72,xz04,xz37,xz40,xz54,Zhu}.

For origin-symmetric convex bodies, B\"or\"oczky, Lutwak, Yang, and Zhang \cite{xz08} solved the logarithmic Minkowski problem by characterizing even cone-volume measures via the subspace concentration condition, together with a complementary subspace splitting in the equality case (see also \cite{xz07,xz34,xz05} for connections to the log-Brunn–Minkowski conjecture and centroid-centered bodies). Without symmetry, however, cone-volume measures may fail to satisfy subspace concentration \cite{BHZ}. In the discrete non-symmetric setting, Zhu \cite{Zhu} proved existence when the support is in general position and is not contained in any closed hemisphere. B\"or\"oczky, Heged\H{u}s, and Zhu \cite{BHZ} further introduced a sharp sufficient condition formulated in terms of \emph{essential subspaces} (subspaces positively spanned by the prescribed normals contained in them) and showed that equality can occur whenever the remaining normals lie in a complementary subspace (see also \cite{CLZ} for general Borel measures). Parallel studies of solution multiplicity and extremal configurations for polytopes were studied in  \cite{xz64,xz65,xz67,Pollehn,LLSX,CLX}.

A distinct line of study in integral geometry replaces volume variations by variations of chord-length functionals. Following Gardner and Zhang's work on radial mean bodies \cite{xz24}, Lutwak, Xi, Yang, and Zhang \cite{xz51} developed chord measures and their Minkowski problems, which were further extended to the $L_p$ and logarithmic settings in \cite{XYZ,GXZ}. More recently, Xi and Zhao \cite{XZ} introduced the fractional affine area measure $\F(K,\cdot)$ of a convex body $K$ as the first variation of the affine-invariant chord functional $\Phi_q(K)$ for $q>-1$, $q\neq 0$ (see also \cite{xz33} for related fractional affine inequalities and \cite{ZQ} for stationarity equations). Multiplying by the support function yields the logarithmic fractional affine area measure
\[
d\G(K,\cdot)=h_K\,d\F(K,\cdot).
\]
The fractional affine area measure is defined by integrating over the
boundary of $K$. At each boundary point $x$, the integrand involves the
$q$th powers of the lengths of chords through $x$. The weight assigned
to a direction depends on the lengths of all chords of $K$ parallel to
that direction. Thus, for a polytope $P$, the mass at a facet normal
depends on the geometry of the whole polytope. The equation
$\G(P,\cdot)=\mu$ is therefore nonlocal, even when $\mu$ is discrete.
 Xi and Zhao \cite[Theorem~1.3]{XZ} proved existence of an origin-symmetric solution for finite even Borel measures satisfying strict subspace concentration inequalities on all proper nonzero subspaces.

The aim of this paper is to study a discrete version of the logarithmic fractional affine area measure $\G$ without symmetry assumptions. Let $U=\{u_1,\ldots,u_N\}\subset\Sn$ be a set of distinct unit vectors that positively spans $\R^n$ (meaning every vector in $\R^n$ is a nonnegative linear combination of elements of $U$), and let $\mu=\sum_{i=1}^N a_i\delta_{u_i}$ with $a_i>0$. Set
\[
M=\sum_{i=1}^N a_i,\qquad p_i=\frac{a_i}{M},\qquad p(E)=\sum_{u_i\in E}p_i
\]
for any linear subspace $E\subset\R^n$. Following \cite{BHZ}, a subspace $E$ is \emph{essential} for $U$ if $U\cap E$ positively spans $E$. We say that $\mu$ satisfies the \emph{essential subspace concentration condition} if
\begin{equation}\label{concentration}
p(E)\leq \frac{\dim E}{n}
\end{equation}
holds for every essential subspace $E$ with $0<\dim E<n$, and whenever equality holds in \eqref{concentration}, there exists a linear complement $E'$ of $E$ in $\R^n$ such that $U\subset E\cup E'$.

Our first main result establishes existence for arbitrary discrete data satisfying this condition.

\begin{main}\label{exist}
Let $q\in(-1,0)\cup(0,\infty)$ and let $\mu$ be a finite Borel measure on $S^{n-1}$. If $U\subset\Sn$ positively spans $\R^n$ and $\mu=\sum_{i=1}^N a_i\delta_{u_i}$ satisfies the essential subspace concentration condition, then there exists a convex polytope $P\in\mathcal{K}_o^n$ such that $\G(P,\cdot)=\mu$. Moreover, the set of outer unit facet normals of $P$ is precisely $U$.
\end{main}

Theorem~\ref{exist} removes the symmetry hypothesis of \cite[Theorem~1.3]{XZ} and accommodates equality in \eqref{concentration}. Suppose that $U$ positively spans $\R^n$ and that every $n$ vectors
in $U$ are linearly independent. Then each $j$-dimensional subspace
with $1\le j<n$ contains at most $j$ vectors of $U$. Since at least
$j+1$ vectors are needed to positively span a $j$-dimensional space,
there is no proper nonzero essential subspace. Hence condition
\eqref{concentration} is satisfied for every choice of positive
weights $a_i$. At the classical order $q=n$, we verify in Section~\ref{preliminaries} that $\Phi_n(P)=(n+1)V(P)^2$ and $F^{(a)}_{0,n}(P,\cdot)=n(n+1)V(P)V_P(\cdot)$, so Theorem~\ref{exist} recovers the discrete existence theorem of \cite{BHZ} up to a global dilation. For general $q$, we use the centered logarithmic entropy together
with the functional $(n+q)^{-1}\log\Phi_q$. When equality
holds in \eqref{concentration}, the prescribed directions split into
complementary blocks. The transformation law of $\Phi_q$ shows that
the difference of these two functionals is unchanged when the
corresponding factors are dilated independently. We can therefore
normalize each factor separately in the compactness argument.

When the prescribed directions lie in complementary subspaces, we
obtain a necessary mass balance and describe families of solutions.
Suppose $\R^n=E_1\oplus\cdots\oplus E_k$ with $U\subset\bigcup_{r=1}^k E_r$, and set $U_r=U\cap E_r$ and $d_r=\dim E_r$. We say that the conditional weights $p_i/p(E_r)$ ($u_i\in U_r$) satisfy the \emph{strict essential subspace inequality within $E_r$} if $p(H)/p(E_r)<\dim H/d_r$ for every proper nonzero subspace $H\subset E_r$ positively spanned by $U_r\cap H$. In the product coordinates \eqref{product}--\eqref{block-map} associated with this direct sum, let $A_s$ denote the linear map acting as dilation by $s_r>0$ on the $r$th factor $E_r$.

\begin{main}\label{blocks}
Let $U\subset\Sn$ positively span $\R^n$ and be contained in a union of complementary nonzero subspaces $E_1,\ldots,E_k$.  Let $q\in(-1,0)\cup(0,\infty)$ and let $\mu$ be a finite Borel measure on $S^{n-1}$.
\begin{enumerate}
\item Any solution $P$ of $\G(P,\cdot)=\mu$ must satisfy the mass balance
\begin{equation}\label{balance}
p(E_r)=\frac{d_r}{n}\qquad(1\leq r\leq k).
\end{equation}
Conversely, if \eqref{balance} holds and the conditional weights $p_i/p(E_r)$ satisfy the strict essential subspace inequality within each $E_r$, then a solution exists.
\item If $P$ is a solution, then $A_s P$ is also a solution whenever $\prod_{r=1}^k s_r^{d_r}=1$. For $k>1$, this yields a $(k-1)$-parameter family of distinct polytopes.
\item If $U_r$ consists of $d_r+1$ vectors for every $r=1,\ldots,k$, then \eqref{balance} is both necessary and sufficient for existence, and every solution is obtained from a single solution via the factor dilations in part~{\rm(2)}.
\end{enumerate}
\end{main}

In particular, Theorem~\ref{blocks} yields uniqueness up to dilation for simplices ($k=1$, $N=n+1$) and an exact solvability criterion and classification for parallelotopes ($k=n$, $d_r=1$; see Corollary~\ref{parallelotopes}).

The essential subspace concentration condition
\eqref{concentration} is sufficient for existence by
Theorem~\ref{exist}, but it is not necessary in general.
The following theorem gives examples for which the condition fails.
\begin{main}\label{truncation}
Let $q\in(-1,0)\cup(0,\infty)$, and $\tau\in(0,1)$. There exist a polytope $P\subset\R^n$ obtained by truncating one vertex of a regular simplex and placing the origin appropriately in its interior, and an essential line $E$ for its facet normals such that
\[
\frac{\G(P,E\cap\Sn)}{\G(P,\Sn)}=\tau,
\]
while no linear complement of $E$ contains all the remaining facet normals.
\end{main}

Thus, for $\tau>1/n$ the inequality \eqref{concentration} fails, and for $\tau=1/n$ its complementary support condition fails. This extends the classical truncated-pyramid construction of \cite[Example~6.1]{BHZ} to all fractional orders $q>-1$, including negative orders where chord integrals diverge near facet boundaries. Finally, in Section~\ref{sec-leading}, we analyze the quantitative rate at which mass vanishes on a truncated vertex as the truncation depth $\delta\downarrow 0$ for $-1<q<0$. We prove in Theorem~\ref{sharp-facet} that the mass of the newly created facet scales as $C_q\delta^{n-1+q}$ without any simplicity assumption on the vertex, and in Theorem~\ref{planar-cut-limits} we evaluate the joint limit as $\delta\downarrow 0$ and $q\downarrow -1$ in the plane, showing that the two iterated limits fail to commute.

\section{Preliminaries}\label{preliminaries}

Throughout the paper,  we always assume 
$n\geq 2$ for the $n$-dimensional Euclidean space $\R^n$, $V$
 denotes the  $n$-dimensional Lebesgue measure in  $\R^n$, and $du$ denotes the sphere Lebesgue measure on $\Sn$. A convex body $K$ in $\mathbb{R}^n$ is a compact convex set in $\mathbb{R}^n$ with nonempty interior, whose  support function $h_K:\mathbb R^n\rightarrow \mathbb{R}$ is defined by
 \begin{equation*}
 	h_K(x)=\max\big\{x\cdot y: y\in K\big\}, \quad x\in\mathbb{R}^n.
 \end{equation*}
 The surface area measure $S_K$ of $K$ is given by
\[
S_K(\omega)=\HH^{n-1}\big(\{x\in\partial K:\nu_K(x)\in\omega\}\big)
\]
for every Borel set $\omega\subset\Sn$, where $\HH^{n-1}$ is $(n-1)$-dimensional Hausdorff measure and $\nu_K$ is the outer unit normal defined $\HH^{n-1}$-almost everywhere on $\partial K$. 

For $u\in\Sn$ and $y\in u^\perp$, write $X_K(y,u)=\HH^1(K\cap(y+\R u))$ for the chord length of $K$ along the line $y+\R u$. For $x\in\intr K$, let $\ell_+(x,u)=\max\{t\geq 0:x+tu\in K\}$. Integrating $(L-s)^q$ along a chord of length $L$ for $q>-1$ gives
\[
I_q(K,u):=\int_{u^\perp}X_K(y,u)^{q+1}\,dy=(q+1)\int_K \ell_+(x,u)^q\,dx,
\]
linking directional chord integrals to the radial mean bodies of Gardner and Zhang \cite{xz24}, chord measures \cite{xz51,XYZ,GXZ}, and affine fractional Sobolev inequalities \cite{xz33} (see also \cite{xz21,Nagel,ABcov,RegChord,xz60,xz68} for chord distributions in geometric tomography).

Following Xi and Zhao \cite[Section~2]{XZ}, for $q\in(-1,0)\cup(0,\infty)$ and a convex body $K$ in $\mathbb{R}^n$, the star body $S_q K$ and the fractional integral affine surface area $\Phi_q(K)$ are defined by
\begin{align}
&\rho_{S_qK}(u)^q=I_q(K,u)=\int_{u^\perp}X_K(y,u)^{q+1}\,dy,\label{def-functional}\\
&\Phi_q(K)=V(S_qK)^{q/n}=\left(\frac{1}{n}\int_{\Sn}\rho_{S_qK}(u)^n\,du\right)^{q/n},\label{def-functional-2}
\end{align}
where $\rho_{S_qK}$ is the radial function of $S_qK$. For$K\in\mathcal{K}_o^n$, Xi and Zhao \cite[Definitions~3.1 and 3.9]{XZ} define the fractional affine area measure $\F(K,\cdot)$ and its logarithmic ($p=0$) counterpart $\G(K,\cdot)$ for every Borel set $\eta\subset\Sn$ by
\begin{align}
\F(K,\eta)&=\frac{q+1}{2n}\int_{\nu_K^{-1}(\eta)}\int_{\Sn}\rho_{S_qK}(u)^{n-q}X_K(x,u)^q\,du\,d\HH^{n-1}(x),\label{unweighted}\\
d\G(K,\cdot)&=h_K\,d\F(K,\cdot).\label{weighted}
\end{align}
When $K$ has $C^2$ boundary with everywhere positive Gauss curvature and $h=h_K$, changing variables via the inverse Gauss map $x_h(u)=\nabla_S h(u)+h(u)u$ shows that prescribing $\G(K,\cdot)=f(u)\,du$ corresponds to the nonlocal Monge--Amp\`ere equation
\[
h(u)\mathcal{W}_{q,h}(u)\det\!\big(\nabla_S^2 h(u)+h(u)I\big)=f(u),
\]
where $\mathcal{W}_{q,h}(u)=\frac{q+1}{2n}\int_{\Sn}I_q(K,v)^{(n-q)/q}X_K(x_h(u),v)^q\,dv$. For general measures, Xi and Zhao \cite[Theorems~1.2 and 1.3]{XZ} solved the unweighted problem $\F(K,\cdot)=\mu$ and established existence of an origin-symmetric solution to $\G(K,\cdot)=\mu$ when $\mu$ is a finite even Borel measure satisfying $\mu(E\cap\Sn)/\mu(\Sn)<\dim E/n$ for all proper nonzero subspaces $E$. (For related work on dual curvature measures, including problems
in which the same given star body is used for every $K$, see
\cite{xz36,xz06,xz35,BF,xz70,xz17,xz14}.)

\subsection{Properties on polytopes and variational formulas}

We list some basic  properties of $\Phi_q$ and $\G$ needed in our proofs. By \cite[Section~3]{XZ}, the double integral in \eqref{unweighted} converges for all $q>-1$, $q\neq 0$, and is translation invariant. For a polytope $P\in\mathcal{K}_o^n$, the outer integral in \eqref{unweighted} reduces to the relative interiors of the facets of $P$. Let $x$ lie in the relative interior of a facet of $P$. If the line
$x+\R u$ crosses the plane of the facet, it cuts a chord of positive
length in $P$, so $X_P(x,u)>0$. Hence each facet contributes a positive
mass at its outer unit normal, and $\supp\G(P,\cdot)$ consists exactly
of these normals. More generally, for any convex body $K\in\mathcal{K}_o^n$, choosing an interior ball around $0$ shows that from every regular boundary point $x$, a set of directions of positive spherical measure meets that ball, so the inner integral in \eqref{unweighted} is strictly positive everywhere on $\nu_K^{-1}(\Sn)$. Since $h_K>0$, it follows that $\G(K,\eta)=0$ if and only if $S_K(\eta)=0$. In particular, if $\G(K,\cdot)$ is finitely supported, then $S_K$ is finitely supported, and Minkowski's theorem implies that $K$ must be a polytope.

For any linear transformation $A\in\mathrm{GL}(\R^n)$ with $\det A>0$ and any $u\in\Sn$, write $v=Au/|Au|$.  For $y\in u^\perp$,
the map $A$ sends the line $y+\R u$ to the line $By+\R v$, where
\[
B=\operatorname{proj}_{v^\perp}\circ A|_{u^\perp}
\]
satisfies $|\det B|=\det A/|Au|$. Since $Au=|Au|v$, lengths along this line are multiplied by $|Au|$.
Thus
\[
X_{AK}(By,v)=|Au|X_K(y,u).
\]
Changing variables in \eqref{def-functional} yields
\[
I_q(AK,v)=(\det A)|Au|^q I_q(K,u),\qquad \rho_{S_q(AK)}(v)=(\det A)^{1/q}|Au|\rho_{S_qK}(u),
\]
so $S_q(AK)=(\det A)^{1/q}A(S_qK)$. Raising $V(S_q(AK))=(\det A)^{1+n/q}V(S_qK)$ to the power $q/n$ gives the affine transformation law
\begin{equation}\label{affine}
\Phi_q(AK)=(\det A)^{1+q/n}\Phi_q(K).
\end{equation}
Note also that $\Phi_q$ is translation invariant, monotone increasing under set inclusion (for $q<0$, the two negative exponents $q$ and $q/n$ in \eqref{def-functional-2} reverse inequalities twice), and continuous in the Hausdorff metric: if $rB^n\subset K$ and the Hausdorff distance $d_H(K_j,K)=\xi_j\to 0$, then $(1-\xi_j/r)K\subset K_j\subset (1+\xi_j/r)K$, whence $\Phi_q(K_j)\to\Phi_q(K)$ by \eqref{affine}.

For a vector of positive heights $b=(b_1,\ldots,b_N)$, define $[b]_U=\bigcap_{i=1}^N\{x\in\R^n:x\cdot u_i\leq b_i\}$. Since $U$ positively spans $\R^n$, $c_U:=\min_{v\in\Sn}\max_i(v\cdot u_i)>0$, which ensures $(\min_i b_i)B^n\subset [b]_U\subset c_U^{-1}(\max_i b_i)B^n$. When $P=[b]_U$ with $b_i=h_P(u_i)>0$ for all $i$ and $P_t=[(b_i e^{tg_i})_{i=1}^N]_U$ for $g=(g_1,\ldots,g_N)\in\R^N$, \cite[Theorem~3.10]{XZ} gives
\[
\left.\frac{d}{dt}\right|_{t=0}\log\Phi_q(P_t)=2\Phi_q(P)^{-n/q}\sum_{i=1}^N g_i\,\G(P,\{u_i\}).
\]
Setting $g_i=1$ for all $i$ gives $P_t=e^t P$, so \eqref{affine} yields $\frac{d}{dt}\big|_{t=0}\log\Phi_q(P_t)=n+q$. Solving for the total mass produces
\begin{equation}\label{total-mass}
\G(P,\Sn)=\frac{n+q}{2}\Phi_q(P)^{n/q},
\end{equation}
and the logarithmic variational identity takes the normalized form
\begin{equation}\label{variation}
\left.\frac{1}{n+q}\frac{d}{dt}\right|_{t=0}\log\Phi_q(P_t)=\sum_{i=1}^N g_i\,\frac{\G(P,\{u_i\})}{\G(P,\Sn)}.
\end{equation}
Furthermore, counting homogeneity degrees in \eqref{def-functional}--\eqref{weighted} gives
\begin{equation}\label{homogeneity}
\G(\lambda P,\cdot)=\lambda^{n(n+q)/q}\G(P,\cdot)\qquad(\lambda>0).
\end{equation}

At the classical order $q=n$, integrating $V(P)=\frac{1}{n}\int_{\Sn}\ell_+(x,u)^n\,du$ over $x\in P$ and applying Fubini's theorem yields
\[
V(P)^2=\frac{1}{n(n+1)}\int_{\Sn}I_n(P,u)\,du=\frac{\Phi_n(P)}{n+1}.
\]
Differentiating along $P_t$ and comparing with $\frac{d}{dt}\big|_{t=0}V(P_t)=\sum_i g_i h_P(u_i)\HH^{n-1}(F_i)=n\sum_i g_i V_P(\{u_i\})$ shows that $F^{(a)}_{0,n}(P,\cdot)=n(n+1)V(P)V_P(\cdot)$.

Finally, comparing any convex body $K$ with a translated John ellipsoid $\mathcal{B}$ satisfying $\mathcal{B}\subset K\subset n\mathcal{B}$ and applying \eqref{affine} yields \cite[Lemma~5.2]{XZ}: there exist constants $c,C>0$, depending only on $n$ and $q$, such that
\begin{equation}\label{volume-comparison}
c\,V(K)^{1+q/n}\leq \Phi_q(K)\leq C\,V(K)^{1+q/n}.
\end{equation}

\section{Proof of the existence theorem}

Let $\mathcal{P}(U)$ be the family of all full-dimensional polytopes whose outer unit facet normals form a subset of $U$. Note that $\mathcal{P}(U)$ is nonempty as it contains $[(1,\ldots,1)]_U$, and every $P\in\mathcal{P}(U)$ is determined by its support values on $U$ via $P=[(h_P(u_i))_{i=1}^N]_U$. For $P\in\mathcal{P}(U)$, define
\begin{align}
\E(P)&=\max_{z\in\intr P}\sum_{i=1}^N p_i\log\bigl(h_P(u_i)-z\cdot u_i\bigr),\label{entropy}\\
J(P)&=\E(P)-\frac{1}{n+q}\log\Phi_q(P).\label{objective}
\end{align}
For each $P\in\mathcal{P}(U)$, the function $z\mapsto\sum_{i=1}^N p_i\log(h_P(u_i)-z\cdot u_i)$ has Hessian $-\sum_{i=1}^N p_i(h_P(u_i)-z\cdot u_i)^{-2}(u_i\otimes u_i)$, which is strictly negative definite on $\intr P$ because $U$ spans $\R^n$ and $p_i>0$. Since this function tends to $-\infty$ as $z\to\partial P$, it attains its maximum at a unique point $z(P)\in\intr P$. We say that $P$ is \emph{centered} if $z(P)=0$, in which case vanishing of the gradient in \eqref{entropy} at $z=0$ yields
\begin{equation}\label{center-balance}
\sum_{i=1}^N \frac{p_i u_i}{h_P(u_i)}=0.
\end{equation}
From \eqref{entropy} and \eqref{affine}, $\E(P+x)=\E(P)$ and $\E(\lambda P)=\E(P)+\log\lambda$ for all $x\in\R^n$ and $\lambda>0$, so $J(P)$ is invariant under both translations and dilations.

We next verify the continuity of $z(\cdot)$ and $\E(\cdot)$ under Hausdorff convergence. If $P_j\in\mathcal{P}(U)$ converges in the Hausdorff metric to a full-dimensional polytope $P$, place the origin at a fixed interior point of $P$. Setting $b_i=h_P(u_i)>0$ and $b_{i,j}=h_{P_j}(u_i)$, uniform convergence of support functions gives $\eta_j=\max_i|b_{i,j}/b_i-1|\to 0$, so $(1-\eta_j)[b]_U\subset P_j\subset (1+\eta_j)[b]_U$. Hence $P=[b]_U\in\mathcal{P}(U)$. Evaluating \eqref{entropy} at $0$ bounds $\E(P_j)$ below by $\sum_i p_i\log b_{i,j}$, preventing any cluster point of $z(P_j)$ from lying on $\partial P$. Testing the maximizing inequality for $z(P_j)$ against any fixed $w\in\intr P$ shows that every cluster point of $z(P_j)$ maximizes the limiting entropy, so uniqueness implies $z(P_j)\to z(P)$ and $\E(P_j)\to\E(P)$.

\begin{lemma}\label{strict-entropy}
Let $U$ positively span a Euclidean space of dimension $m\geq 1$, and let the weights $p_i>0$ satisfy $\sum_i p_i=1$ and $p(H)<\dim H/m$ for every proper nonzero essential subspace $H$. Then among all centered polytopes of volume $1$ in $\mathcal{P}(U)$, $\E$ is bounded below and its upper sublevel sets are compact in the Hausdorff metric.
\end{lemma}

\begin{proof}
This is the centered compactness consequence of \cite[Lemma~4.5]{BHZ}. For completeness, we include the short diameter bound derived from \eqref{center-balance}. When $m=1$, a centered interval $[-a,1-a]$ with weights $p_-,p_+$ at $-1,1$ satisfies $p_-/a=p_+/(1-a)$, so $a=p_-$ and the set is a singleton.

Suppose $m\geq 2$ and let $\{P_j\}\subset\mathcal{P}(U)$ be a sequence of centered polytopes of volume $1$ with $\diam(P_j)\to\infty$. Write $h_{i,j}=h_{P_j}(u_i)$. Passing to a subsequence and relabeling, we may assume $h_{1,j}\leq\cdots\leq h_{N,j}$ for all $j$ and that each consecutive ratio $h_{i+1,j}/h_{i,j}$ converges in $[1,\infty]$. Partition $\{u_1,\ldots,u_N\}$ into contiguous blocks $G_1,\ldots,G_\ell$ by starting a new block precisely where $h_{i+1,j}/h_{i,j}\to\infty$, and let $b_{r,j}=\min_{u_i\in G_r}h_{i,j}$. Then $h_{i,j}/b_{r,j}$ has a finite positive limit for every $u_i\in G_r$, while $b_{r+1,j}/b_{r,j}\to\infty$ for $1\leq r<\ell$. Since $\max_i h_{i,j}\geq c_U\max_{x\in P_j}|x|\geq (c_U/2)\diam(P_j)\to\infty$ and $1=V_m(P_j)\geq V_m(B^m)(\min_i h_{i,j})^m$, we have $\max_i h_{i,j}/\min_i h_{i,j}\to\infty$, so $\ell\geq 2$.

Set $H_0=\{0\}$ and $H_r=\operatorname{span}(G_1\cup\cdots\cup G_r)$. We show by induction on $r$ that $G_1\cup\cdots\cup G_r$ positively spans $H_r$. Letting $\pi$ denote orthogonal projection onto $H_{r-1}^\perp$, multiplying \eqref{center-balance} by $b_{r,j}$ and projecting gives
\[
0=\sum_{s=r}^\ell \sum_{u_i\in G_s} p_i\frac{b_{r,j}}{h_{i,j}}\pi u_i \longrightarrow \sum_{u_i\in G_r} p_i\beta_i\pi u_i\qquad (j\to\infty),
\]
where $\beta_i=\lim_{j\to\infty}(b_{r,j}/h_{i,j})>0$ for $u_i\in G_r$. Solving for $-\pi u_i$ shows that every linear combination of $\{\pi u_i:u_i\in G_r\}$ is a nonnegative combination. Hence for any $x\in H_r$, writing $\pi x=\sum_{u_i\in G_r}c_i\pi u_i$ ($c_i\geq 0$) leaves $x-\sum_{u_i\in G_r}c_i u_i\in H_{r-1}$, which by the induction hypothesis is a nonnegative combination of $G_1\cup\cdots\cup G_{r-1}$. Moreover, any $u_i\in U\cap H_r$ is a nonnegative combination of $G_1\cup\cdots\cup G_r$, so sublinearity of $h_{P_j}$ yields $h_{i,j}\leq C_i b_{r,j}$, forcing $u_i\in G_1\cup\cdots\cup G_r$. Thus $U\cap H_r=G_1\cup\cdots\cup G_r$, and each $H_r$ ($1\leq r<\ell$) is a proper nonzero essential subspace.

Put $m_r=\dim H_r-\dim H_{r-1}$ and $\gamma_r=\sum_{u_i\in G_r}p_i$. Because $G_1\cup\cdots\cup G_r$ positively spans $H_r$, its convex hull contains a relative ball of radius $\sigma_r>0$ about $0$ in $H_r$, so $h_{P_j}(v)\leq C_r b_{r,j}$ for all unit $v\in H_r$. Choosing an orthonormal basis of $H_r\cap H_{r-1}^\perp$ for each $r$ encloses $P_j$ in a rectangular box of side lengths $2C_r b_{r,j}$, giving $1=V_m(P_j)\leq C_0\prod_{r=1}^\ell b_{r,j}^{m_r}$, or $\sum_{r=1}^\ell (m_r/m)\log b_{r,j}\geq -(\log C_0)/m$. Since $h_{i,j}\geq b_{r,j}$ for $u_i\in G_r$, we have $\E(P_j)\geq \sum_{r=1}^\ell \gamma_r\log b_{r,j}$. Setting $D_r=p(H_r)-\dim H_r/m$ (with $D_0=D_\ell=0$) and summing by parts gives
\[
\E(P_j)\geq \sum_{r=1}^{\ell-1}\left(\frac{\dim H_r}{m}-p(H_r)\right)\log\frac{b_{r+1,j}}{b_{r,j}}-C_1 \geq \alpha\log\frac{b_{\ell,j}}{b_{1,j}}-C_1\longrightarrow +\infty,
\]
where $\alpha=\min_{1\leq r<\ell}(\dim H_r/m-p(H_r))>0$.

Consequently, for every $M_0\in\R$, the centered volume-one
polytopes satisfying $\E(P)\le M_0$ have uniformly bounded
diameter. By the Blaschke selection theorem, the continuity of
volume, and the continuity of $z(\cdot)$ and $\E(\cdot)$ proved
above, the sublevel set
\[
\{P:\ z(P)=0,\ V(P)=1,\ \E(P)\le M_0\}
\]
is compact.

It remains to show that $\E$ is bounded from below. Otherwise, there
would be a sequence of centered volume-one polytopes $P_j$ such that
$\E(P_j)\le -j$. This sequence lies in the compact sublevel set
$\{\E\le0\}$. Hence a subsequence converges to a centered
volume-one polytope $P$. By the continuity of $\E$, its entropy
converges to the finite value $\E(P)$, a contradiction.
\end{proof}

\begin{lemma}\label{split}
Under the hypotheses of Theorem~\ref{exist}, there exists a direct sum decomposition $\R^n=E_1\oplus\cdots\oplus E_k$ with $U=\bigcup_{r=1}^k U_r$, where $U_r=U\cap E_r$ positively spans $E_r$ and $p(E_r)=d_r/n$ for $d_r=\dim E_r$. Moreover, the conditional weights $p_i/p(E_r)$ on each $U_r$ satisfy the strict essential subspace inequality within $E_r$.
\end{lemma}

\begin{proof}
We decompose iteratively starting from the single block $B=\R^n$. At each step, every current block $B$ is positively spanned by $U\cap B$ and satisfies $p(B)=\dim B/n$. If $p(H)/p(B)<\dim H/\dim B$ for every proper nonzero essential subspace $H\subset B$, we retain $B$. Otherwise, choose a proper nonzero essential $H\subset B$ with $p(H)/p(B)=\dim H/\dim B$, so that $p(H)=\dim H/n$. Since $U\cap H=(U\cap B)\cap H$, $H$ is also essential in $\R^n$, so the equality clause of \eqref{concentration} supplies a linear complement $W$ of $H$ in $\R^n$ with $U\subset H\cup W$. Put $B'=B\cap W$. Every vector in $U\cap B$ lies in either $H$ or $B'$, and $U\cap B$ spans $B$, so $B=H\oplus B'$. Projecting positive linear combinations in $B$ along $H$ onto $B'$ shows that $U\cap B'$ positively spans $B'$. Because $0\notin U$, $U\cap B$ is the disjoint union of $U\cap H$ and $U\cap B'$, giving
\[
p(B')=p(B)-p(H)=\frac{\dim B-\dim H}{n}=\frac{\dim B'}{n}.
\]
Replacing $B$ by $H$ and $B'$ strictly increases the number of nonzero summands, so the process terminates in at most $n-1$ splits.
\end{proof}

We now set up the product coordinates associated with any direct sum $\R^n=\bigoplus_{r=1}^k E_r$ satisfying $U\subset\bigcup_{r=1}^k E_r$. Let $\pi_r:\R^n\to E_r$ be the orthogonal projection onto $E_r$, and define the linear map $T:\R^n\to\prod_{r=1}^k E_r$ into the external orthogonal product by
\begin{equation}\label{product}
Tx=(\pi_1 x,\ldots,\pi_k x),\qquad TP=P_1\times\cdots\times P_k,
\end{equation}
where $P_r=\{y\in E_r:y\cdot u_i\leq h_P(u_i)\text{ for all }u_i\in U_r\}$. Since $\ker T=(\sum_{r=1}^k E_r)^\perp=\{0\}$ and $\dim(\prod_r E_r)=n$, $T$ is a linear isomorphism. For $u_i\in U_r$, we have $x\cdot u_i=(\pi_r x)\cdot u_i$, so $x\in P$ if and only if $Tx\in\prod_{r=1}^k P_r$. Surjectivity of $T$ then gives $TP=\prod_{r=1}^k P_r$, with each $P_r$ full-dimensional and bounded in $E_r$ and $h_{P_r}(u_i)=h_P(u_i)$. For $s=(s_1,\ldots,s_k)$ with $s_r>0$, define
\begin{equation}\label{block-map}
A_s=T^{-1}\operatorname{diag}(s_1 I_{E_1},\ldots,s_k I_{E_k})T,\qquad \det A_s=\prod_{r=1}^k s_r^{d_r}.
\end{equation}
For $u_i\in U_r$, $(A_s x)\cdot u_i=s_r(\pi_r x)\cdot u_i=s_r(x\cdot u_i)$, whence $h_{A_s P}(u_i)=s_r h_P(u_i)$.

\begin{proposition}\label{attainment}
Under the hypotheses of Theorem~\ref{exist}, the functional $J$ attains its infimum on $\mathcal{P}(U)$.
\end{proposition}

\begin{proof}
Using the decomposition from Lemma~\ref{split} and maximizing independently over each factor in \eqref{product} splits the entropy in \eqref{entropy} as
\begin{equation}\label{entropy-split}
\E(P)=\sum_{r=1}^k p(E_r)\E_r(P_r),
\end{equation}
where $\E_r$ is the entropy on $E_r$ with conditional weights $p_i/p(E_r)$. Under $A_s$, $\E_r(s_r P_r)=\E_r(P_r)+\log s_r$, while \eqref{affine} gives $(n+q)^{-1}\log\Phi_q(A_s P)=(n+q)^{-1}\log\Phi_q(P)+\sum_{r=1}^k (d_r/n)\log s_r$. Since $p(E_r)=d_r/n$, we obtain
\[
J(A_s P)-J(P)=\sum_{r=1}^k\left(p(E_r)-\frac{d_r}{n}\right)\log s_r=0.
\]
Given any $P\in\mathcal{P}(U)$, we may therefore translate and apply a suitable $A_s$ so that each factor $P_r$ satisfies $z(P_r)=0$ and $V_{d_r}(P_r)=1$ without changing $J(P)$. For every such normalized polytope $P$, $V(P)=|\det T|^{-1}\prod_{r=1}^k V_{d_r}(P_r)=|\det T|^{-1}$, so \eqref{volume-comparison} bounds $|(n+q)^{-1}\log\Phi_q(P)|\leq C$ uniformly. By Lemma~\ref{strict-entropy}, each $\E_r(P_r)$ has a finite lower bound $L_r$, so $\inf_{\mathcal{P}(U)} J\geq\sum_{r=1}^k p(E_r)L_r - C > -\infty$.

Now let $\{P_j\}\subset\mathcal{P}(U)$ be a normalized minimizing sequence with $J(P_j)\to\inf_{\mathcal{P}(U)} J$, and choose $A_0\in\R$ bounding $J(P_j)+C$ from above. Then for every $r=1,\ldots,k$,
\[
\E_r(P_{r,j})\leq \frac{A_0-\sum_{s\neq r}p(E_s)L_s}{p(E_r)}.
\]
By Lemma~\ref{strict-entropy}, each sequence $\{P_{r,j}\}$ lies in a compact family of centered volume-one polytopes in $E_r$, so $P_{r,j}\subset R_r B_{E_r}$ for some $R_r\geq 1$. Moreover, with $\theta_i=p_i/p(E_r)$ for $u_i\in U_r$, the bound $L_r\leq \E_r(P_{r,j})\leq \theta_i\log h_{P_{r,j}}(u_i)+(1-\theta_i)\log R_r$ implies
\begin{equation}\label{factor-balls}
\ell_r B_{E_r}\subset P_{r,j}\subset R_r B_{E_r},\qquad \ell_r=\min_{u_i\in U_r}\exp\left(\frac{L_r-(1-\theta_i)\log R_r}{\theta_i}\right)>0.
\end{equation}
Passing to a common convergent subsequence $P_{r,j}\to P_r$ across all $r=1,\ldots,k$, we have $V_{d_r}(P_r)=1$ and $P:=T^{-1}(\prod_{r=1}^k P_r)\in\mathcal{P}(U)$ satisfies $d_H(P_j,P)\to 0$ and $V(P)=|\det T|^{-1}>0$. By continuity of $\E$ and $\Phi_q$, $J(P)=\lim_{j\to\infty} J(P_j)=\inf_{\mathcal{P}(U)} J$.
\end{proof}

\begin{proof}[Proof of Theorem~\ref{exist}]
Let $P\in\mathcal{P}(U)$ be a minimizer of $J$ given by Proposition~\ref{attainment}, translated so that $z(P)=0$. Write $b_i=h_P(u_i)>0$ for $i=1,\ldots,N$. Fix any $g=(g_1,\ldots,g_N)\in\R^N$, and for $|t|$ small put $b_i(t)=b_i e^{tg_i}$ and $P_t=[b(t)]_U$. With $G=\max_i |g_i|$, we have $e^{-|t|G}P\subset P_t\subset e^{|t|G}P$, so $0\in\intr P_t$ and $P_t\in\mathcal{P}(U)$.

Consider the auxiliary function
\[
L(t)=\max_{z\in\intr P_t}\sum_{i=1}^N p_i\log\bigl(b_i e^{tg_i}-z\cdot u_i\bigr).
\]
For $z\in\intr P_t$, the gradient equation for the log sum is $B(t,z):=\sum_{i=1}^N p_i u_i/(b_i e^{tg_i}-z\cdot u_i)=0$. By \eqref{center-balance}, $B(0,0)=0$, and its Jacobian $D_z B(0,0)=\sum_{i=1}^N p_i b_i^{-2}(u_i\otimes u_i)$ is positive definite because $U$ spans $\R^n$. By the implicit function theorem, there is a continuously differentiable curve $z(t)$ near $t=0$ with $z(0)=0$ and $B(t,z(t))=0$. By strict concavity of the log sum on $\intr P_t$, $z(t)$ is its unique maximizer for small $|t|$, so $L(t)=\sum_{i=1}^N p_i\log(b_i e^{tg_i}-z(t)\cdot u_i)$. Differentiating at $t=0$ and applying \eqref{center-balance} yields
\[
L'(0)=\sum_{i=1}^N p_i g_i - z'(0)\cdot\sum_{i=1}^N \frac{p_i u_i}{b_i}=\sum_{i=1}^N p_i g_i.
\]
Since $h_{P_t}(u_i)\leq b_i e^{tg_i}$ for all $i$, we have $\E(P_t)\leq L(t)$ for all small $|t|$, with equality at $t=0$ because $b_i=h_P(u_i)$. Minimality of $P$ on $\mathcal{P}(U)$ therefore gives
\[
L(t)-\frac{1}{n+q}\log\Phi_q(P_t)\geq \E(P_t)-\frac{1}{n+q}\log\Phi_q(P_t)=J(P_t)\geq J(P)
\]
for all small $|t|$, with equality at $t=0$. Thus the differentiable function $\psi(t):=L(t)-(n+q)^{-1}\log\Phi_q(P_t)$ attains a local minimum at $t=0$, so $\psi'(0)=0$. By \eqref{variation}, this reads
\[
\sum_{i=1}^N p_i g_i=\sum_{i=1}^N g_i\,\frac{\G(P,\{u_i\})}{\G(P,\Sn)}.
\]
Since $g\in\R^N$ is arbitrary, choosing $g$ to be the $j$th standard basis vector yields $\G(P,\{u_j\})=p_j\G(P,\Sn)>0$ for every $j=1,\ldots,N$. By \eqref{unweighted}, every $u_j$ must support an $(n-1)$-dimensional facet of $P$, so the outer unit facet normals of $P$ coincide exactly with $U$. Finally, setting $\lambda=(M/\G(P,\Sn))^{q/(nd)}>0$ and using \eqref{homogeneity}, we obtain $\G(\lambda P,\{u_j\})=Mp_j=a_j$ for all $j=1,\ldots,N$.
\end{proof}

\section{Mass balance for complementary supports}

\begin{proof}[Proof of Theorem~\ref{blocks}]
In the product coordinates \eqref{product}, projecting the positive spanning property of $U$ along the complementary summands shows that $U_r$ positively spans $E_r$ for each $r=1,\ldots,k$.

(1) Suppose first that $P\in\mathcal{P}(U)$ with $0\in\intr P$ solves $\G(P,\cdot)=\mu$. Choosing $g_i=1$ for $u_i\in U_r$ and $g_i=0$ otherwise in \eqref{variation} produces $P_t=A_s P$ with $s_r=e^t$ and $s_j=1$ for $j\neq r$. Since $\det A_s=e^{td_r}$, \eqref{affine} and \eqref{variation} give
\[
p(E_r)=\frac{\G(P,E_r\cap\Sn)}{\G(P,\Sn)}=\left.\frac{1}{n+q}\frac{d}{dt}\right|_{t=0}\log\Phi_q(P_t)=\frac{d_r}{n},
\]
which proves \eqref{balance}. Conversely, assume \eqref{balance} holds and that the conditional weights $p_i/p(E_r)$ satisfy the strict essential subspace inequality within each $E_r$. Let $H\subset\R^n$ be any proper nonzero essential subspace, and set $H_r=H\cap E_r$. Since $U\cap H\subset\bigcup_{r=1}^k H_r$ spans $H$ and $\R^n=\bigoplus_{r=1}^k E_r$, we have $H=\bigoplus_{r=1}^k H_r$. Moreover, projecting positive combinations of $U\cap H$ onto $E_r$ shows that each nonzero $H_r$ is essential in $E_r$. Thus $p(H_r)/p(E_r)\leq \dim H_r/d_r$ for all $r$, with strict inequality whenever $0<\dim H_r<d_r$. Multiplying by $p(E_r)=d_r/n$ and summing gives
\[
\frac{\dim H}{n}-p(H)=\sum_{r=1}^k \frac{d_r}{n}\left(\frac{\dim H_r}{d_r}-\frac{p(H_r)}{p(E_r)}\right)\geq 0.
\]
Equality holds if and only if $H_r\in\{\{0\},E_r\}$ for every $r$. Setting $I=\{r:H_r=E_r\}$, we then have $H=\bigoplus_{r\in I}E_r$, and its linear complement $H'=\bigoplus_{r\notin I}E_r$ satisfies $U\subset H\cup H'$. Hence $\mu$ satisfies \eqref{concentration}, and Theorem~\ref{exist} yields a solution.

(2) For any $s=(s_1,\ldots,s_k)$ with $s_r>0$ and any $g=(g_1,\ldots,g_N)\in\R^N$, let $P_t=[(h_P(u_i)e^{tg_i})_{i=1}^N]_U$. Since $h_{A_s P}(u_i)=s_{r(i)}h_P(u_i)$ for $u_i\in U_{r(i)}$, we have $A_s P_t=[(h_{A_s P}(u_i)e^{tg_i})_{i=1}^N]_U$. By \eqref{affine}, $\log\Phi_q(A_s P_t)-\log\Phi_q(P_t)=\frac{n+q}{n}\log\det A_s$ is independent of $t$. Differentiating at $t=0$ via \eqref{variation} shows that $A_s P$ and $P$ have identical normalized $\G$-masses at every $u_i\in U$. Combining this with \eqref{total-mass} and \eqref{affine} gives
\begin{equation}\label{block-action}
\G(A_s P,\cdot)=(\det A_s)^{1+n/q}\G(P,\cdot).
\end{equation}
Thus $A_s P$ solves $\G(A_s P,\cdot)=\mu$ whenever $\prod_{r=1}^k s_r^{d_r}=1$. If $s\neq s'$, say $s_r\neq s_r'$, then $h_{A_s P}(u_i)=s_r h_P(u_i)\neq s_r' h_P(u_i)=h_{A_{s'}P}(u_i)$ for any $u_i\in U_r$, so the resulting $(k-1)$-parameter family consists of distinct polytopes.

(3) Suppose $|U_r|=d_r+1$ for each $r$. Since $U_r$ positively spans $E_r$, there is a linear relation $\sum_{u_i\in U_r}c_i u_i=0$ with $c_i>0$ for all $u_i\in U_r$ (obtained by expressing each $-u_i$ as a nonnegative combination of $U_r$ and summing over $i$), and the space of linear dependencies of $U_r$ is one-dimensional since $\dim E_r=d_r$. Consequently, no proper subset of $U_r$ is linearly dependent, so $E_r$ contains no proper nonzero essential subspaces and the conditional inequality in part~(1) holds vacuously.

Now let $P$ and $Q$ be any two solutions of $\G(\cdot,\cdot)=\mu$. For each $r=1,\ldots,k$, define
\[
s_r=\frac{\sum_{u_i\in U_r}c_i h_Q(u_i)}{\sum_{u_i\in U_r}c_i h_P(u_i)}>0,
\]
and set $v_i=h_Q(u_i)-s_r h_P(u_i)$ for $u_i\in U_r$, so $\sum_{u_i\in U_r}c_i v_i=0$. Representing $U_r$ as the rows of a $(d_r+1)\times d_r$ matrix $M_r$ of rank $d_r$, we have $\ker M_r^\top=\R c$, so $v=(v_i)_{u_i\in U_r}\in c^\perp=\operatorname{im} M_r$. Setting $y_r=(M_r^\top M_r)^{-1}M_r^\top v\in E_r$ and $x=T^{-1}(y_1,\ldots,y_k)\in\R^n$, we obtain $x\cdot u_i=v_i$ for all $u_i\in U$, whence $h_{A_s P+x}(u_i)=h_Q(u_i)$ for every $u_i\in U$, i.e., $Q=A_s P+x$. By translation invariance of total mass and \eqref{block-action}, $M=\G(Q,\Sn)=\G(A_s P,\Sn)=(\det A_s)^{1+n/q}M$, which forces $\det A_s=1$ and $\G(A_s P,\cdot)=\mu$. Finally, translation invariance of $\F$ implies $\F(Q,\{u_i\})=\F(A_s P,\{u_i\})>0$, so comparing logarithmic masses gives $h_Q(u_i)=h_{A_s P}(u_i)$, i.e., $x\cdot u_i=0$ for all $u_i\in U$. Since $U$ spans $\R^n$, $x=0$ and $Q=A_s P$.
\end{proof}

\begin{corollary}\label{parallelotopes}
Let $u_1,\ldots,u_n\in\Sn$ be linearly independent unit vectors, and prescribe positive masses $a_j^+$ and $a_j^-$ at $u_j$ and $-u_j$ for $j=1,\ldots,n$. For every $q\in(-1,0)\cup(0,\infty)$, the data are realizable if and only if
\[
a_j^++a_j^-=\frac{M}{n}\qquad(1\leq j\leq n).
\]
When the data are realizable, every solution is a parallelotope whose support heights satisfy $h_P(u_j)/h_P(-u_j)=a_j^+/a_j^-$, and all solutions are obtained from a single solution by varying the $n$ widths $w_j=h_P(u_j)+h_P(-u_j)$ subject to $\prod_{j=1}^n w_j=\text{const}$.
\end{corollary}

\begin{proof}
Applying Theorem~\ref{blocks} with $k=n$ and $E_j=\R u_j$ immediately gives the necessity and sufficiency of $a_j^++a_j^-=M/n$. In the coordinates $Tx=(x\cdot u_j)_{j=1}^n$, any polytope $P$ with outer facet normals $\{\pm u_1,\ldots,\pm u_n\}$ satisfies $TP=\prod_{j=1}^n[-h_j^-,h_j^+]$ with $h_j^\pm=h_P(\pm u_j)>0$. Reflection across the center of $P$ interchanges the two facets with normals $\pm u_j$, so by \eqref{unweighted} and translation invariance, $\F(P,\{u_j\})=\F(P,\{-u_j\})=:b_j>0$. Matching logarithmic masses gives $b_j h_j^\pm=a_j^\pm$, so $h_j^+/h_j^-=a_j^+/a_j^-$. Setting $C=T^{-1}([-1/2,1/2]^n)$, any parallelotope $P$ with widths $w_j=h_j^-+h_j^+$ is a translate of $A_w C$, and \eqref{block-action} gives $\G(P,\Sn)=\G(C,\Sn)(\prod_{j=1}^n w_j)^{1+n/q}$, completing the classification.
\end{proof}

\section{An essential line of a truncated simplex}

\begin{lemma}\label{cut-continuity}
Fix $q\in(-1,0)\cup(0,\infty)$. Let $K\in\mathcal{K}_o^n$ be a polytope, let $a$ be a vertex of $K$, and let $w\in\Sn$ lie in the interior of the normal cone of $K$ at $a$. Put $H=h_K(w)$ and $K_\delta=K\cap\{x\in\R^n:x\cdot w\leq H-\delta\}$ for $\delta>0$. As $\delta\downarrow 0$, $\G(K_\delta,\{u\})\to\G(K,\{u\})$ for every outer facet normal $u$ of $K$, while $\G(K_\delta,\{w\})\to 0$.
\end{lemma}

\begin{proof}
Since $w$ lies in the interior of the normal cone at $a$, $H>0$ and $b\cdot w<H$ for every vertex $b\neq a$ of $K$. Choosing a point $x_i$ in the relative interior of each facet $F_i$ of $K$, let
\[
\delta_0=\min\Big\{H,\ \min_{b\in\operatorname{vert}(K),\,b\neq a}(H-b\cdot w),\ \min_i(H-x_i\cdot w)\Big\}>0.
\]
For $0<\delta<\delta_0$, $K_\delta$ is a polytope whose facets consist of the truncated facets $F_i\cap K_\delta$ together with the new facet $K\cap\{x:x\cdot w=H-\delta\}$ of outer normal $w$, and $h_{K_\delta}(u_i)=h_K(u_i)$ for every old facet normal $u_i$. Because $0\in K$, every point of $\lambda K$ with $\lambda:=1-\delta/H$ satisfies $x\cdot w\leq \lambda H=H-\delta$, so
\[
\lambda K\subset K_\delta\subset K.
\]
By \eqref{def-functional}, \eqref{affine}, and \eqref{total-mass}, we obtain $\lambda^{n+q}\leq I_q(K_\delta,u)/I_q(K,u)\leq 1$ for all $u\in\Sn$,
\[
\sup_{u\in\Sn}\left|\log\frac{\rho_{S_q K_\delta}(u)}{\rho_{S_q K}(u)}\right|\leq\frac{n+q}{|q|}|\log\lambda|,
\]
and $M_\delta:=\G(K_\delta,\Sn)\to M:=\G(K,\Sn)$ as $\delta\downarrow 0$.

Fix an old facet $F$ with outer normal $v$. For each $x\in\operatorname{relint}(F)$ and $u\in\Sn$ with $u\cdot v\neq 0$, the interval $\{s\in\R:x+su\in K_\delta\}$ increases as $\delta\downarrow 0$ to $\{s\in\R:x+su\in K\}$, whose length $X_K(x,u)$ is strictly positive. Hence $X_{K_\delta}(x,u)^q\to X_K(x,u)^q$ almost everywhere on $\operatorname{relint}(F)\times\Sn$. Applying Fatou's lemma to \eqref{unweighted}--\eqref{weighted} gives
\[
\liminf_{\delta\downarrow 0}\G(K_\delta,\{u_j\})\geq \G(K,\{u_j\})
\]
for every old facet normal $u_j$. Since $\G(K_\delta,\{w\})\geq 0$ and $$\sum_j\G(K_\delta,\{u_j\})+\G(K_\delta,\{w\})=M_\delta\to M=\sum_j\G(K,\{u_j\}),$$ it follows that $\G(K_\delta,\{u_j\})\to\G(K,\{u_j\})$ for each $j$ and $\G(K_\delta,\{w\})\to 0$.

Finally, we note a quantitative upper bound when $-1<q<0$. Write $K=\bigcap_i\{x:x\cdot v_i\leq h_i\}$ via its facets, and set $I=\{i:a\cdot v_i=h_i\}$. In rescaled coordinates $x=a+\delta y$, the section of the tangent cone $D_a=\{y\in\R^n:y\cdot w=-1,\ y\cdot v_i\leq 0\ (i\in I)\}$ is a bounded $(n-1)$-dimensional polytope (since $y\cdot w<0$ on the unit sphere of the tangent cone, and the ray from $a$ to $0\in\intr K$ lies strictly inside $D_a$). For $i\notin I$, $s_i:=h_i-a\cdot v_i>0$, so for small $\delta>0$ the new facet of $K_\delta$ is precisely $a+\delta D_a$. Setting $L_i(y)=-y\cdot v_i>0$ on $\operatorname{relint}(D_a)$ for $i\in I$, any inward ray from $a+\delta y$ stays in $K_\delta$ at least until distance $\min\{\min_{i\in I}\delta L_i(y),\,\min_{i\notin I}s_i/2\}$, whence
\[
X_{K_\delta}(a+\delta y,u)^q\leq \delta^q\sum_{i\in I}L_i(y)^q + \sum_{i\notin I}(s_i/2)^q.
\]
Slicing $D_a$ orthogonally to $\nabla_{w^\perp}L_i$ shows $\int_{D_a}L_i(y)^q\,dA(y)<\infty$ for $q>-1$. Integrating over $a+\delta D_a$ (with area element $\delta^{n-1}dA(y)$) in \eqref{unweighted}--\eqref{weighted} yields
\begin{equation}\label{new-cut-bound}
0\leq \G(K_\delta,\{w\})\leq C(K,w,q)\big(\delta^{n-1+q}+\delta^{n-1}\big)\qquad(-1<q<0).
\end{equation}
\end{proof}

\begin{proof}[Proof of Theorem~\ref{truncation}]
Let $S\subset\R^n$ be a regular simplex centered at the origin with unit inradius and outer unit facet normals $u_0,u_1,\ldots,u_n$. By symmetry, $\sum_{i=0}^n u_i=0$, $u_i\cdot u_j=-1/n$ for $i\neq j$, and $\F(S,\{u_i\})=b>0$ is independent of $i$. For $t\in(0,1)$, set $z_t=(1-(n+1)t)u_0$. Then
\[
h_{S-z_t}(u_0)=(n+1)t>0,\qquad h_{S-z_t}(u_i)=\frac{n+1}{n}(1-t)>0\quad(1\leq i\leq n),
\]
so $z_t\in\intr S$.

Let $a=-n u_0$ be the vertex of $S$ opposite the facet with normal $u_0$. The incident facet normals $u_1,\ldots,u_n$ are linearly independent (their Gram matrix has eigenvalues $1/n$ and $1+1/n$), and $w=-u_0=\sum_{i=1}^n u_i$ lies in the interior of the normal cone at $a$ with $h_S(w)=n$. For small $\delta>0$, set $S_\delta=S\cap\{x:x\cdot w\leq n-\delta\}$. Let $b_{0,\delta}=\F(S_\delta,\{u_0\})$, $c_\delta=\F(S_\delta,\{w\})$, and $b_{1,\delta}=\F(S_\delta,\{u_i\})$ ($1\leq i\leq n$, equal by symmetry). By translation invariance of total mass in \eqref{total-mass} (or \cite[Theorem~3.16]{XZ}), the unweighted measure satisfies $\sum_{u}\F(S_\delta,\{u\})u=0$, which gives $b_{0,\delta}=b_{1,\delta}+c_\delta$. Hence the total logarithmic mass $M_\delta=\G(S_\delta,\Sn)$ is
\[
M_\delta=b_{0,\delta}+n b_{1,\delta}+(n-\delta)c_\delta=(n+1)b_{1,\delta}+(n+1-\delta)c_\delta.
\]
By Lemma~\ref{cut-continuity}, $(n-\delta)c_\delta\to 0$ and $M_\delta\to (n+1)b>0$ as $\delta\downarrow 0$, so $\varepsilon_\delta:=(n+1-\delta)c_\delta/M_\delta\in(0,1)$ satisfies $\varepsilon_\delta\to 0$.

For $P_{\delta,t}=S_\delta-z_t$, we have $0\in\intr P_{\delta,t}$ whenever $0<t<1-\delta/(n+1)$, and the fraction of logarithmic mass carried by the essential line $E=\R u_0=\{\pm u_0\}$ is
\[
f_\delta(t)=\frac{(n+1)t\,b_{0,\delta}+((n+1)(1-t)-\delta)c_\delta}{M_\delta}=\varepsilon_\delta+(1-\varepsilon_\delta)t.
\]
Given any $\tau\in(0,1)$, choose $\delta>0$ small enough that $\varepsilon_\delta<\tau$ and $\delta/(n+1)<1-\tau$. Then $t_\delta:=(\tau-\varepsilon_\delta)/(1-\varepsilon_\delta)$ satisfies $0<t_\delta<\tau<1-\delta/(n+1)$ and $f_\delta(t_\delta)=\tau$. Finally, the remaining facet normals $u_1,\ldots,u_n$ span $\R^n$, so no proper linear subspace, and in particular no linear complement of $E$, can contain them.
\end{proof}

\section{The leading term at a truncated vertex}\label{sec-leading}

Retaining the notation $K,a,w,H,I,D_a$ of Lemma~\ref{cut-continuity} with the origin fixed in $\intr K$, set
\[
m_q(\delta)=\G(K_\delta,\{w\}),\qquad U_w^-=\{u\in\Sn:u\cdot w<0\},\qquad W_q(P,u)=I_q(P,u)^{(n-q)/q}.
\]
For $y\in\operatorname{relint}(D_a)$ and $u\in U_w^-$, define
\[
Z(y,u)=\max_{i\in I}\frac{(u\cdot v_i)_+}{-y\cdot v_i},\qquad r_+=\max\{r,0\}.
\]

\begin{theorem}\label{sharp-facet}
For $n\geq 2$ and any fixed $q\in(-1,0)$,
\begin{align}
m_q(\delta)&=\delta^{n-1+q}\bigl(C_q(K,a,w)+O_{K,a,w,q}(\delta^{-q})\bigr)\qquad(\delta\downarrow 0),\label{sharp-law}\\
C_q(K,a,w)&=\frac{(1+q)H}{n}\int_{U_w^-}W_q(K,u)\int_{D_a}Z(y,u)^{-q}\,dA(y)\,du\in(0,\infty),\label{sharp-constant}
\end{align}
where $dA$ denotes $(n-1)$-dimensional Euclidean area and $0^{-q}=0$. 
\end{theorem}

\begin{proof}
Set $p=-q\in(0,1)$ throughout this proof. At $x=a+\delta y\in\operatorname{relint}(a+\delta D_a)$, almost every line through $x$ has a unique unit direction $u\in U_w^-$, and the chord $K_\delta\cap(x+\R u)$ lies entirely in the ray $\{x+\delta tu:t\geq 0\}$. Comparing $x+\delta tu$ against the defining inequalities $x\cdot v_i\leq h_i$ of $K$ shows that the reciprocal rescaled chord length is
\[
Z_\delta(y,u):=\frac{\delta}{X_{K_\delta}(a+\delta y,u)}=\max\{Z(y,u),R_\delta(y,u)\},\qquad R_\delta(y,u):=\max_{i\notin I}\frac{\delta(u\cdot v_i)_+}{s_i-\delta y\cdot v_i},
\]
where $s_i=h_i-a\cdot v_i>0$ for $i\notin I$ (with the empty maximum taken to be $0$). Since $D_a$ is compact, $0\leq R_\delta(y,u)\leq c\delta$ uniformly for small $\delta>0$, whence $0\leq Z_\delta^p-Z^p\leq (c\delta)^p$ and $Z^p\leq \sum_{i\in I}(-y\cdot v_i)^{-p}$. Slicing $D_a$ orthogonally to each nonconstant incident linear form $L_i(y)=-y\cdot v_i$ shows that $\sup_{u\in U_w^-}\int_{D_a}Z(y,u)^p\,dA(y)<\infty$ for $p<1$.

Using the area Jacobian $d\HH^{n-1}(a+\delta y)=\delta^{n-1}\,dA(y)$ and folding the even spherical integrand onto $U_w^-$, \eqref{unweighted}--\eqref{weighted} give the exact identity
\begin{equation}\label{exact-rescaled-mass}
\frac{m_q(\delta)}{\delta^{n-1+q}}=\frac{(1+q)(H-\delta)}{n}\int_{U_w^-}W_q(K_\delta,u)\int_{D_a}Z_\delta(y,u)^p\,dA(y)\,du.
\end{equation}
From $(1-\delta/H)K\subset K_\delta\subset K$, we have $|W_q(K_\delta,u)-W_q(K,u)|=O(\delta)$ uniformly in $u\in\Sn$. Replacing $H-\delta$, $W_q(K_\delta,u)$, and $Z_\delta^p$ in \eqref{exact-rescaled-mass} by $H$, $W_q(K,u)$, and $Z^p$ incurs an error of $O(\delta+\delta^p)=O(\delta^p)$, proving \eqref{sharp-law}. For positivity of $C_q$, pick any incident normal $v_i$ ($i\in I$); since $v_i\neq w$, the unit vector in direction $v_i-w$ satisfies $u\cdot w<0$ and $u\cdot v_i>0$, which persists on an open neighborhood in $U_w^-$ where $Z(y,u)>0$ throughout $\operatorname{relint}(D_a)$.
\end{proof}

When $n=2$, $D_a=[y_0,y_1]$ is a line segment of length $L=|y_1-y_0|>0$ with unit tangent $e=(y_1-y_0)/L$. Labeling the two incident outer unit normals $v_0,v_1$ so that $y_j\cdot v_j=0$, define for $u\in U_w^-$:
\[
A(u)=\frac{(u\cdot v_0)_+}{-e\cdot v_0},\qquad B(u)=\frac{(u\cdot v_1)_+}{e\cdot v_1},\qquad b_P(u)=\HH^1(P|u^\perp).
\]

\begin{theorem}\label{planar-cut-limits}
In dimension $n=2$, the fixed-order coefficient in \eqref{sharp-constant} evaluates to
\begin{equation}\label{plane-cut-coeff}
C_q(K,a,w)=\frac{HL^{1+q}}{2}\int_{U_w^-}W_q(K,u)\bigl(A(u)+B(u)\bigr)^{-q}\,du.
\end{equation}
Furthermore, as $\delta\downarrow 0$ and $q\downarrow -1$ jointly,
\begin{equation}\label{plane-joint}
\frac{m_q(\delta)}{\delta^{1+q}}\longrightarrow C_*(K,a,w)=\frac{H}{2}\int_{U_w^-}\frac{A(u)+B(u)}{b_K(u)^3}\,du>0.
\end{equation}
In particular, the two iterated limits of $m_q(\delta)$ are
\begin{equation}\label{plane-iterated}
\lim_{q\downarrow -1}\lim_{\delta\downarrow 0}m_q(\delta)=0,\qquad \lim_{\delta\downarrow 0}\lim_{q\downarrow -1}m_q(\delta)=C_*(K,a,w).
\end{equation}
\end{theorem}

\begin{proof}
Write $p=-q\in(0,1)$ and $\epsilon=1-p=1+q$. Parametrizing $D_a$ by $y(s)=y_0+se$ ($0<s<L$), we have $Z(y(s),u)=\max\{A(u)/s,\,B(u)/(L-s)\}$. Splitting at $s_0=LA/(A+B)$ (when $A+B>0$) gives
\begin{equation}\label{exact-segment}
\epsilon\int_0^L Z(y(s),u)^p\,ds = A^p s_0^{1-p}+B^p(L-s_0)^{1-p}=L^{1-p}(A+B)^p,
\end{equation}
which remains valid when $A=0$ or $B=0$. Substituting \eqref{exact-segment} into \eqref{sharp-constant} gives \eqref{plane-cut-coeff}. Moreover, since $0\leq Z_\delta^p-Z^p\leq (c\delta)^p$,
\begin{equation}\label{segment-error}
0\leq \epsilon\int_0^L Z_\delta(y(s),u)^p\,ds - L^\epsilon(A+B)^p \leq \epsilon L(c\delta)^p.
\end{equation}

For any fixed planar convex body $P$, the chord length profile on $P|u^\perp$ is concave on an interval of length $b_P(u)$ with maximum $D(u)$ bounded uniformly away from $0$ and $\infty$. Comparing with a piecewise linear tent function of the same peak gives
\[
\frac{b_P(u)D(u)^\epsilon}{1+\epsilon}\leq I_q(P,u)\leq b_P(u)D(u)^\epsilon.
\]
Using $\lambda K\subset K_\delta\subset K$ with $\lambda=1-\delta/H$ and $\alpha=(2-q)/q=-3+O(\epsilon)$, it follows that $|\log(I_q(K_\delta,u)/b_K(u))|\leq C(\epsilon+\delta/H)$ and hence
\[
\sup_{u\in S^1}\big|W_q(K_\delta,u)-b_K(u)^{-3}\big|\leq C(\epsilon+\delta/H)
\]
uniformly for $0<\epsilon\leq 1/2$ and small $\delta>0$. Meanwhile, since $z\mapsto L^\epsilon z^{1-\epsilon}-z$ is $O(\epsilon)$ uniformly on bounded intervals $0\leq z\leq M_0$, \eqref{segment-error} gives $\sup_{u\in U_w^-}\big|\epsilon\int_0^L Z_\delta^{1-\epsilon}\,ds-(A(u)+B(u))\big|\leq C\epsilon$. Inserting these two uniform bounds into \eqref{exact-rescaled-mass} yields
\[
\left|\frac{m_{-1+\epsilon}(\delta)}{\delta^\epsilon}-C_*(K,a,w)\right|\leq C_{K,a,w}(\epsilon+\delta/H),
\]
proving \eqref{plane-joint}. Finally, \eqref{plane-iterated} follows from \eqref{sharp-law} at fixed $q>-1$ and from applying the fixed-body weight limit to $P=K_\delta$ at fixed small $\delta>0$ followed by $\delta\downarrow 0$.
\end{proof}

For the regular simplex $S$ of unit inradius in Theorem~\ref{truncation} (with $a=-nu_0$, $w=-u_0$, and support height $H=h_S(w)$ after any interior-preserving translation), the constant $C_q$ in \eqref{sharp-constant} reduces to a single spherical integral. Put $T(u)=\sum_{i=1}^n (u\cdot u_i)_+$, $R(u)=(n+1)/\sum_{i=0}^n(u\cdot u_i)_+$, $V_S=V(S)$, and $|D_a|=\HH^{n-1}(D_a)=\sqrt{n}(1+1/n)^{-(n-1)/2}/(n-1)!$. In barycentric coordinates $\xi_i=(1-x\cdot u_i)/(n+1)$ on $S$, the exit distance $\ell_+(x,u)$ has survival function $\mathbb{P}\{\ell_+\geq s\}=(1-s/R(u))^n$ for $0<s<R(u)$, while in linear coordinates $\eta_i=-y\cdot u_i$ ($1\leq i\leq n$) mapping $D_a$ onto the standard $(n-1)$-simplex, $1/Z(y,u)$ has survival function $(1-sT(u))^{n-1}$ for $0<s<1/T(u)$. Computing the resulting beta integrals gives
\begin{align}
I_q(S,u)&=(1+q)n V_S R(u)^q\,\mathrm{B}(1+q,n),\label{simplex-I}\\
C_q&=\frac{(1+q)H}{n}|D_a|(n-1)\mathrm{B}(1+q,n-1)\int_{U_w^-}I_q(S,u)^{(n-q)/q}T(u)^{-q}\,du,\label{simplex-C}
\end{align}
where $\mathrm{B}(\alpha,\beta)=\int_0^1 t^{\alpha-1}(1-t)^{\beta-1}\,dt$.

In the planar case ($n=2$), taking $S$ to be the equilateral triangle of unit inradius with $k=1/\sqrt{3}$, $b_0(\theta)=3\sin\theta+\sqrt{3}\cos\theta$, and $B_\theta=(\sin\theta-k\cos\theta)_+$ on $0<\theta<\pi/2$, substituting $t=\tan\theta$ and $z=3(t-k)/(3t+\sqrt{3})$ in \eqref{plane-cut-coeff}--\eqref{plane-joint} yields the closed-form expressions
\begin{equation}\label{triangle-explicit}
C_q=H\left(\frac{2}{\sqrt{3}}\right)^{1+q}\left(\frac{(6\sqrt{3})^{q+1}}{q+2}\right)^{(2-q)/q}\frac{3^{q-1}}{2\sqrt{3}(1-q)},\qquad C_*=\frac{H}{36\sqrt{3}}.
\end{equation}
In particular, for the centered equilateral triangle ($H=2$), $C_*=1/(18\sqrt{3})$, whereas for $S-z_t$ in Theorem~\ref{truncation} ($H=3(1-t)$), $C_*=(1-t)/(12\sqrt{3})$.

\section*{\textbf{Acknowledgments}}
The authors developed the main ideas
and approach of this work and are responsible for the mathematical
results and proofs. ChatGPT 6 was used as an assistive tool in
exploring some proof strategies, checking calculations, and improving
the language and presentation of the manuscript.


\begin{thebibliography}{99}

\bibitem{xz01} A. Aleksandrov, Über die Oberflächenfunktion eines konvexen Körpers. (Bemerkung zur Arbeit ``Zur Theorie der gemischten Volumina von konvexen Körpern''), \emph{Rec. Math. N.S. [Mat. Sbornik]} \textbf{6(48)} (1939), 167--174.

\bibitem{ABcov} G. Averkov and G. Bianchi, Confirmation of Matheron's conjecture on the covariogram of a planar convex body, \emph{J. Eur. Math. Soc.} \textbf{11} (2009), no.~6, 1187--1202. \href{https://doi.org/10.4171/JEMS/179}{doi:10.4171/JEMS/179}.

\bibitem{xz03} G. Bianchi, K. Böröczky, A. Colesanti, and D. Yang, The $L_p$-Minkowski problem for $-n<p<1$, \emph{Adv. Math.} \textbf{341} (2019), 493--535.

\bibitem{xz04} K. J. Böröczky, The logarithmic Minkowski conjecture and the $L_p$-Minkowski problem, in \emph{Harmonic analysis and convexity}, Adv. Anal. Geom., vol.~9, De Gruyter, Berlin, 2023, 83--118.

\bibitem{BF} K.~J. B\"or\"oczky and F. Fodor, The $L_p$ dual Minkowski problem for $p>1$ and $q>0$, \emph{J. Differential Equations} \textbf{266} (2019), 7980--8033. \href{https://doi.org/10.1016/j.jde.2018.12.020}{doi:10.1016/j.jde.2018.12.020}.

\bibitem{BHZ} K.~J. B\"or\"oczky, P. Heged\H us and G. Zhu, On the discrete logarithmic Minkowski problem, \emph{Int. Math. Res. Not. IMRN} \textbf{2016} (2016), no.~6, 1807--1838. \href{https://arxiv.org/abs/1409.7907}{Authors' version, arXiv:1409.7907}.

\bibitem{xz05} K. J. Böröczky and M. Henk, Cone-volume measure of general centered convex bodies, \emph{Adv. Math.} \textbf{286} (2016), 703--721.

\bibitem{xz06} K. J. Böröczky, M. Henk, and H. Pollehn, Subspace concentration of dual curvature measures of symmetric convex bodies, \emph{J. Differential Geom.} \textbf{109} (2018), no.~3, 411--429.

\bibitem{xz07} K. J. Böröczky, E. Lutwak, D. Yang, and G. Zhang, The log-Brunn-Minkowski inequality, \emph{Adv. Math.} \textbf{231} (2012), 1974--1997.

\bibitem{xz08} K. J. Böröczky, E. Lutwak, D. Yang, and G. Zhang, The logarithmic Minkowski problem, \emph{J. Amer. Math. Soc.} \textbf{26} (2013), no.~3, 831--852.

\bibitem{xz14} C. Chen, Y. Huang, and Y. Zhao, Smooth solutions to the $L_p$ dual Minkowski problem, \emph{Math. Ann.} \textbf{373} (2019), no.~3--4, 953--976.

\bibitem{xz17} S. Chen and Q.-R. Li, On the planar dual Minkowski problem, \emph{Adv. Math.} \textbf{333} (2018), 87--117.

\bibitem{CLZ} S. Chen, Q.-R. Li and G. Zhu, The logarithmic Minkowski problem for non-symmetric measures, \emph{Trans. Amer. Math. Soc.} \textbf{371} (2019), 2623--2641. \href{https://doi.org/10.1090/tran/7499}{doi:10.1090/tran/7499}.

\bibitem{CLX} Z. Chen, Y.-D. Liu and G. Xiong, The non-symmetric logarithmic Minkowski problem for truncated parallelotopes, \emph{J. Funct. Anal.} \textbf{291} (2026), no.~12, Paper No.~111637. \href{https://doi.org/10.1016/j.jfa.2026.111637}{doi:10.1016/j.jfa.2026.111637}.

\bibitem{xz19} K.-S. Chou and X.-J. Wang, The $L_p$-Minkowski problem and the Minkowski problem in centroaffine geometry, \emph{Adv. Math.} \textbf{205} (2006), 33--83.

\bibitem{Firey} W. J. Firey, $p$-Means of convex bodies, \emph{Math. Scand.} \textbf{10} (1962), 17--24. \href{https://doi.org/10.7146/math.scand.a-10510}{doi:10.7146/math.scand.a-10510}.

\bibitem{xz21} R. J. Gardner, \emph{Geometric tomography}, 2nd ed., Encyclopedia of Mathematics and its Applications, vol.~58, Cambridge University Press, Cambridge, 2006.

\bibitem{xz24} R. J. Gardner and G. Zhang, Affine inequalities and radial mean bodies, \emph{Amer. J. Math.} \textbf{120} (1998), no.~3, 505--528.

\bibitem{GXZ} L. Guo, D. Xi and Y. Zhao, The $L_p$ chord Minkowski problem in a critical interval, \emph{Math. Ann.} \textbf{389} (2024), 3123--3162. \href{https://doi.org/10.1007/s00208-023-02721-8}{doi:10.1007/s00208-023-02721-8}.

\bibitem{xz33} J. Haddad and M. Ludwig, Affine fractional Sobolev and isoperimetric inequalities, \emph{J. Differential Geom.} \textbf{129} (2025), no.~3, 695--724.

\bibitem{RegChord} H. S. Harutyunyan and V. K. Ohanyan, The chord length distribution function for regular polygons, \emph{Adv. Appl. Probab.} \textbf{41} (2009), 358--366. \href{https://doi.org/10.1239/aap/1246886615}{doi:10.1239/aap/1246886615}.

\bibitem{xz34} M. Henk and E. Linke, Cone-volume measures of polytopes, \emph{Adv. Math.} \textbf{253} (2014), 50--62.

\bibitem{xz35} M. Henk and H. Pollehn, Necessary subspace concentration conditions for the even dual Minkowski problem, \emph{Adv. Math.} \textbf{323} (2018), 114--141.

\bibitem{xz36} Y. Huang, E. Lutwak, D. Yang, and G. Zhang, Geometric measures in the dual Brunn-Minkowski theory and their associated Minkowski problems, \emph{Acta Math.} \textbf{216} (2016), no.~2, 325--388.

\bibitem{xz37} Y. Huang, D. Yang, and G. Zhang, Minkowski problems for geometric measures, \emph{Bull. Amer. Math. Soc. (N.S.)} \textbf{62} (2025), no.~3, 359--425.

\bibitem{xz40} A. Kolesnikov and E. Milman, Local $L_p$-Brunn--Minkowski inequalities for $p<1$, \emph{Mem. Amer. Math. Soc.} \textbf{277} (2022), no.~1360.

\bibitem{LLSX} Y. Liu, X. Lu, Q. Sun and G. Xiong, The logarithmic Minkowski problem in $\mathbb R^2$, \emph{Pure Appl. Math. Q.} \textbf{20} (2024), no.~2, 869--902. \href{https://doi.org/10.4310/PAMQ.2024.v20.n2.a5}{doi:10.4310/PAMQ.2024.v20.n2.a5}.

\bibitem{xz44} M. Ludwig, Projection bodies and valuations, \emph{Adv. Math.} \textbf{172} (2002), no.~2, 158--168.

\bibitem{xz48} E. Lutwak, Inequalities for Hadwiger's harmonic Quermassintegrals, \emph{Math. Ann.} \textbf{280} (1988), no.~1, 165--175.

\bibitem{xz49} E. Lutwak, The Brunn-Minkowski-Firey theory. I. Mixed volumes and the Minkowski problem, \emph{J. Differential Geom.} \textbf{38} (1993), 131--150.

\bibitem{xz51} E. Lutwak, D. Xi, D. Yang, and G. Zhang, Chord measures in integral geometry and their Minkowski problems, \emph{Comm. Pure Appl. Math.} \textbf{77} (2024), no.~7, 3277--3330.

\bibitem{xz53} E. Lutwak, D. Yang, and G. Zhang, On the $L_p$-Minkowski problem, \emph{Trans. Amer. Math. Soc.} \textbf{356} (2004), 4359--4370.

\bibitem{xz54} E. Milman, Centro-affine differential geometry and the log-Minkowski problem, \emph{J. Eur. Math. Soc. (JEMS)} \textbf{27} (2025), no.~2, 709--772.

\bibitem{xz55} E. Milman and A. Yehudayoff, Sharp isoperimetric inequalities for affine quermassintegrals, \emph{J. Amer. Math. Soc.} \textbf{36} (2023), no.~4, 1061--1101.

\bibitem{xz56} H. Minkowski, Volumen und Oberfläche, \emph{Math. Ann.} \textbf{57} (1903), no.~4, 447--495.

\bibitem{Nagel} W. Nagel, Orientation-dependent chord length distributions characterize convex polygons, \emph{J. Appl. Probab.} \textbf{30} (1993), no.~3, 730--736. \href{https://doi.org/10.2307/3214779}{doi:10.2307/3214779}.

\bibitem{Pollehn} H. Pollehn, \emph{Subspace concentration of geometric measures}, doctoral dissertation, Technische Universit\"at Berlin, 2019. \href{https://d-nb.info/118242306X/34}{Full text}.

\bibitem{xz59} C. A. Rogers and G. C. Shephard, The difference body of a convex body, \emph{Arch. Math. (Basel)} \textbf{8} (1957), 220--233.

\bibitem{xz60} C. A. Rogers and G. C. Shephard, Convex bodies associated with a given convex body, \emph{J. London Math. Soc.} \textbf{33} (1958), 270--281.

\bibitem{xz62} R. Schneider, Das Christoffel-Problem für Polytope, \emph{Geometriae Dedicata} \textbf{6} (1977), 81--85.

\bibitem{xz63} R. Schneider, \emph{Convex bodies: the Brunn--Minkowski theory}, 2nd expanded ed., Encyclopedia of Mathematics and its Applications, vol.~151, Cambridge University Press, Cambridge, 2014.

\bibitem{xz64} A. Stancu, The discrete planar $L_0$-Minkowski problem, \emph{Adv. Math.} \textbf{167} (2002), 160--174.

\bibitem{xz65} A. Stancu, On the number of solutions to the discrete two-dimensional $L_0$-Minkowski problem, \emph{Adv. Math.} \textbf{180} (2003), 290--323.

\bibitem{XYZ} D. Xi, D. Yang, G. Zhang and Y. Zhao, The $L_p$ chord Minkowski problem, \emph{Adv. Nonlinear Stud.} \textbf{23} (2023), 20220041. \href{https://doi.org/10.1515/ans-2022-0041}{doi:10.1515/ans-2022-0041}.

\bibitem{XZ} D. Xi and Y. Zhao, Fractional affine area measures, \emph{J. Eur. Math. Soc.}, accepted 2026. \href{https://www.yimingzhao.net/files/faam.pdf}{Authors' public manuscript}. The numbering cited here refers to this version.

\bibitem{xz67} G. Xiong, Extremum problems for the cone volume functional of convex polytopes, \emph{Adv. Math.} \textbf{225} (2010), 3214--3228.

\bibitem{xz68} G. Zhang, Restricted chord projection and affine inequalities, \emph{Geom. Dedicata} \textbf{39} (1991), no.~2, 213--222.

\bibitem{ZQ} X. Zhang and D. Qiu, Stationarity equations for fractional affine area measures: ellipsoid rigidity and polytopal solutions, \href{https://arxiv.org/abs/2610.21024}{arXiv:2610.21024}, 2026.

\bibitem{xz70} Y. Zhao, Existence of solutions to the even dual Minkowski problem, \emph{J. Differential Geom.} \textbf{110} (2018), no.~3, 543--572.

\bibitem{Zhu} G. Zhu, The logarithmic Minkowski problem for polytopes, \emph{Adv. Math.} \textbf{262} (2014), 909--931. \href{https://doi.org/10.1016/j.aim.2014.06.004}{doi:10.1016/j.aim.2014.06.004}.

\bibitem{xz72} G. Zhu, The centro-affine Minkowski problem for polytopes, \emph{J. Differential Geom.} \textbf{101} (2015), 159--174.

\end{thebibliography}
\end{document}